\documentclass[11pt,a4paper]{article}
\usepackage[margin=25mm]{geometry}
\usepackage{lmodern}
\usepackage{amsmath,amssymb,amsthm}
\usepackage{float}
\usepackage{tikz}
\usepackage[hidelinks]{hyperref}
\hypersetup{pdftitle={The exact threshold for the multiplicative permutation Tutte inequality}}
\numberwithin{equation}{section}

\newtheorem{theorem}{Theorem}[section]
\newtheorem{lemma}[theorem]{Lemma}

\newtheorem{proposition}[theorem]{Proposition}
\newtheorem{corollary}[theorem]{Corollary}

\newtheorem{conjecture}[theorem]{Conjecture}
\newtheorem{problem}[theorem]{Problem}

\numberwithin{equation}{section}

\makeatletter
\renewenvironment{proof}[1][\proofname]{\par
  \pushQED{\qed}%
  \normalfont\topsep6\p@\@plus6\p@\relax
  \trivlist
  \item[\hskip\labelsep\textbf{\textit{#1\@addpunct{.}}}]\ignorespaces
}{\popQED\endtrivlist\@endpefalse}
\makeatother

\newcommand{\Tt}{\widetilde{T}}
\newcommand{\E}{\mathbb{E}}
\tikzset{
  vertex/.style={circle,inner sep=0pt,outer sep=0pt,minimum size=2.15mm,
                 draw=black,fill=black,line width=.35pt},
  leaf/.style={vertex,minimum size=1.7mm,fill=black!30},
  every label/.style={font=\small,inner sep=2.5pt}
}

\title{The exact threshold for the multiplicative permutation Tutte inequality}
\author{Zhuolong Li$^{\dag}$, Jun Ge$^{\dag}$, Tianlong Ma$^{\ddag}$\\[2pt]
  \small $^{\dag}$School of Mathematical Sciences, Sichuan Normal University, Chengdu, Sichuan 610068, P.R. China\\
  \small $^{\ddag}$School of Science, Jimei University, Xiamen, Fujian 361021, P. R. China}
\date{Email to: zlli715@163.com; mathsgejun@163.com; tianlongma@aliyun.com}

\begin{document}
\maketitle

\begin{abstract}
In order to seek Conde-Merino-Welsh type inequalities for matroids, Beke, Cs\'aji, Csikv\'ari and Pituk 
defined the permutation Tutte polynomial $\Tt_H(x,y)$ for any bipartite graph $H$. In his lecture note on the Tutte polynomial, 
Csikv\'ari posed the problem of finding the smallest real number $x\ge 0$ for which
$\Tt_H(x,0)\Tt_H(0,x)\ge 1$ for every bipartite graph $H$ without isolated vertices.
In this paper, we completely solve this problem. This threshold is the unique real root of
$2x^3-7x^2+7x-3=0$ and is approximately $2.2337519285$.
The threshold is unchanged if parallel edges are allowed in $H$. The same threshold
is valid for the local basis exchange graphs of spanning trees of connected
planar multigraphs without loops or bridges.
The proof uses a maximal matching among certain vertices of degree two
and an estimate for complete bipartite graphs with leaves attached to
a prescribed proportion of the vertices in each part. We also give a
sufficient degree condition at $x=2$.
\end{abstract}



\section{Introduction}

All graphs and matroids are finite. Graphs are undirected and simple
unless otherwise stated. Multigraphs may have loops and parallel edges.
Let $T_G(x,y)$ be the Tutte
polynomial of a connected multigraph $G$. Then $T_G(1,1)$, $T_G(2,0)$ and $T_G(0,2)$
count the spanning trees, the acyclic orientations and the totally cyclic
orientations of $G$, respectively. We refer to~\cite{Notes} for undefined
notions on matroids and graphs.

In 1999, Merino and Welsh \cite{MW} proposed the following inequality for these three
evaluations.

\begin{conjecture}\emph{\cite{MW}}\label{C1}
	For a connected multigraph $G$ without loops or bridges,
	\[
	\max\{T_G(2,0),T_G(0,2)\}\ge T_G(1,1).
	\]
\end{conjecture}

A stronger, multiplicative version was subsequently proposed by
Conde and Merino for loopless $2$-connected multigraphs.

\begin{conjecture}\emph{\cite{CM}}\label{C2}
	For a loopless $2$-connected multigraph $G$,
	\[
	T_G(2,0)T_G(0,2)\ge T_G(1,1)^2.
	\]
\end{conjecture}

The multiplicative formulation naturally extends to matroids and leads
to the problem of determining the least real number $x\ge 0$ for which
\begin{equation}\label{eq:matroid}
	T_M(x,0)T_M(0,x)\ge T_M(1,1)^2
\end{equation}
holds for every loopless and coloopless matroid $M$. Jackson~\cite{Jackson}
proved that \eqref{eq:matroid} holds at $x=3$. This bound was subsequently
improved to $2.9243$ by Beke, Cs\'aji, Csikv\'ari and Pituk~\cite{Bperm},
and to $2.355$ by Csikv\'ari~\cite[Theorem~1.3 and Remark~5.1]{Cs},
who also described a refinement yielding $2.35$.

On the other hand, Beke, Cs\'aji, Csikv\'ari and Pituk~\cite{Bfalse}
constructed a family of matroids by replacing each element of the uniform
matroid $U_{2n,3n}$ (of rank $2n$ on $3n$ elements) by a pair of parallel
elements. They showed that, for every fixed $0\le x<x_0$,
\eqref{eq:matroid} fails for all sufficiently large $n$, where
$x_0=2.22668\ldots$ is the largest real root of $x^3=9(x-1)$.
In particular, the multiplicative Merino--Welsh inequality does not
extend to all loopless and coloopless matroids at $x=2$.
Csikv\'ari~\cite[Conjecture~7.1]{Cs} conjectured that
\eqref{eq:matroid} holds at $x=x_0$. This conjecture was proved by
Liu~\cite{MLiu}, and an alternative inductive proof was subsequently
given by Chen and Xie~\cite{CX}.

An important approach to \eqref{eq:matroid}, introduced by
Beke, Cs\'aji, Csikv\'ari and Pituk~\cite{Bperm}, is to establish
inequalities associated with individual bases of a matroid.
The polynomial underlying this approach is the \emph{permutation Tutte
	polynomial}, which is defined for arbitrary bipartite graphs.

Let $H=(A,B,E)$ be a bipartite multigraph of order $m$.
Given a bijection $\pi:V(H)\to\{1,\ldots,m\}$, a vertex $w$ is said to be
\emph{active} if $\pi(w)>\pi(v)$ for every neighbour $v$ of $w$.
Let $\mathrm{ia}(\pi)$ and $\mathrm{ea}(\pi)$ denote the numbers of
active vertices in $A$ and $B$, respectively. The permutation Tutte
polynomial of $H$ is defined by
\[
\Tt_H(x,y)=\frac{1}{m!}\sum_{\pi}
x^{\mathrm{ia}(\pi)}y^{\mathrm{ea}(\pi)},
\]
where the sum is over all bijections from $V(H)$ to $\{1,\ldots,m\}$.
We adopt the convention that $0^0=1$ and that an empty product equals
$1$. In particular, $\Tt_H(1,1)=1$.

To explain the connection with the ordinary Tutte polynomial, let
$\mathcal B(M)$ denote the set of bases of a matroid $M$.
For each $S\in\mathcal B(M)$, the \emph{local basis exchange graph}
$H[S]$ is the simple bipartite graph with parts $S$ and
$E(M)\setminus S$, in which $e\in S$ and $f\in E(M)\setminus S$
are adjacent if $(S\setminus\{e\})\cup\{f\}\in\mathcal B(M)$.
Averaging the activity expansion of the Tutte polynomial over all
orderings of $E(M)$ gives~\cite{Bperm,Cs}
\[
T_M(x,y)=\sum_{S\in\mathcal B(M)}\Tt_{H[S]}(x,y).
\]
Consequently, for $x\ge 0$, the Cauchy--Schwarz inequality gives
\[
T_M(x,0)T_M(0,x)\ge
\left(\sum_{S\in\mathcal B(M)}
\sqrt{\Tt_{H[S]}(x,0)\Tt_{H[S]}(0,x)}\right)^2.
\]
Since $T_M(1,1)=|\mathcal B(M)|$, a sufficient condition for
\eqref{eq:matroid} is that
$\Tt_{H[S]}(x,0)\Tt_{H[S]}(0,x)\ge 1$ for every basis $S$ of $M$.

A vertex of $H[S]$ is isolated if and only if the corresponding
element is a loop or a coloop of $M$. Thus, to establish
\eqref{eq:matroid} for all loopless and coloopless matroids, it suffices
to prove
\begin{equation}\label{eq:target}
	\Tt_H(x,0)\Tt_H(0,x)\ge 1
\end{equation}
for every bipartite graph $H$ without isolated vertices.
We refer to \eqref{eq:target} as the \emph{multiplicative permutation
	Tutte inequality}. The restriction on isolated vertices is necessary:
an isolated vertex is active in every ordering, and its presence forces
one of the two factors in \eqref{eq:target} to vanish.

Motivated by the above connection between the Tutte polynomial
and the permutation Tutte polynomial, Csikv\'ari posed the
following problem and comments in his lecture notes.

\begin{problem}\emph{\cite{Notes}}
	\label{prob:Csikvari}
	What is the smallest real number $x\ge 0$ for which
	\[
	\Tt_H(x,0)\Tt_H(0,x)\ge 1
	\]
	for every bipartite graph $H$ without isolated vertices? (Any improvement over the current best would be
great.)
\end{problem}

Although Problem~\ref{prob:Csikvari} arises naturally from
the study of \eqref{eq:matroid}, the two threshold problems
are not equivalent a priori. Indeed, the validity of
\eqref{eq:target} for every bipartite graph without isolated
vertices implies the validity of \eqref{eq:matroid} for
every loopless and coloopless matroid, whereas the reverse
implication does not follow from the above argument.
In particular, the optimal constant $x_0$ in
\eqref{eq:matroid} provides a lower bound for the optimal
constant in Problem~\ref{prob:Csikvari}.
It is therefore natural to ask whether this lower bound
can be attained.

Throughout this paper, let $x_*$ denote the unique real root of
$2x^3-7x^2+7x-3=0$, that is, $$x_*=2.2337519285\cdots.$$

Our main result provides a complete solution to
Problem~\ref{prob:Csikvari} and, in particular, shows that
the optimal constant is strictly greater than $x_0$.

\begin{theorem}\label{thm:main}
	
	For $x\ge 0$, $\Tt_H(x,0)\Tt_H(0,x)\ge 1$ holds for every bipartite multigraph
	$H$ without isolated vertices if and only if $x\ge x_*$. For $x\ge x_*$,
	equality holds precisely when $V(H)=\varnothing$.
\end{theorem}

Note that the permutation Tutte polynomial depends only on the
neighbourhoods of the vertices. Replacing each class of parallel edges
by a single edge therefore preserves both the polynomial and the absence
of isolated vertices. Consequently, the threshold in
Theorem~\ref{thm:main} is the same for simple bipartite graphs and
bipartite multigraphs.

Since $x_*>x_0$, Theorem~\ref{thm:main} establishes a strict separation
between the optimal constant for the multiplicative Tutte inequality
on matroids and that for the sufficient condition \eqref{eq:target}
on arbitrary bipartite graphs. One may nevertheless ask whether this
separation is a consequence of allowing arbitrary bipartite graphs
rather than restricting attention to graphs arising from matroid basis
exchanges. Our next result shows that this is not the case, even within
a restricted class of graphic matroids.

Let $T$ be a spanning tree of a connected multigraph $G$.
The local basis exchange graph $H[T]$ has parts $E(T)$ and
$E(G)\setminus E(T)$, with $e\in E(T)$ adjacent to
$f\in E(G)\setminus E(T)$ if and only if $T-e+f$ is a spanning tree
of $G$.

\begin{corollary}\label{cor:graphic}
	The least $x\ge 0$ for which $\Tt_H(x,0)\Tt_H(0,x)\ge 1$ holds for every $H=H[T]$,
	where $T$ is a spanning tree of a connected planar multigraph without
	loops or bridges, is $x_*$.
\end{corollary}

Thus, even for planar multigraphs, requiring
\eqref{eq:target} to hold separately for every spanning tree cannot
yield the sharp matroid constant $x_0$.

The proofs of the two directions of Theorem~\ref{thm:main} are governed
by the same pair of local functions, corresponding to vertices with
no leaf neighbours and vertices with exactly one leaf neighbour.
At the critical value $x=x_*$, these two functions are simultaneously
equal to $1$ at a common auxiliary parameter. This simultaneous
equality leads to the cubic equation defining $x_*$.

To prove the universal bound at $x=x_*$, we first integrate out the
labels of the leaves and apply a correlation inequality to obtain a
product of local estimates. A direct factorisation over individual
vertices with a common integration cutoff is insufficient because of
certain vertices of degree two. We overcome this difficulty by grouping
some of these vertices into pairs using a maximal matching and adjusting
the integration intervals for the remaining ones.

For sharpness, we consider a family of graphs obtained from complete
bipartite graphs by attaching a single leaf to a prescribed proportion
of the vertices in each part. We determine the asymptotic exponential
growth rate of their permutation Tutte evaluations and identify a
proportion for which this rate is equal to $1$ at $x=x_*$ and strictly
less than $1$ for $1\le x<x_*$. Monotonicity then extends the
counterexamples to $0\le x<1$. These graphs also admit realisations as
local basis exchange graphs of connected planar multigraphs, establishing
Corollary~\ref{cor:graphic}.

Although \eqref{eq:target} fails in general at $x=2$, it remains natural,
in view of its connection with the original Merino--Welsh conjecture,
to identify structural conditions under which it holds at this value.
As a further application of our local estimates, we obtain the following
sufficient condition involving the distribution of leaves.

For each vertex $w$ of degree at least two, let $k_w$ denote the number
of its neighbours of degree one, and let $r_w$ denote the number of
its neighbours of degree at least two.

\begin{proposition}\label{prop:two}
	Let $H$ be a simple bipartite graph without isolated vertices. Suppose
	that each vertex $w$ of degree at least two satisfies one of the
	following conditions.
	\begin{enumerate}
		\item[$(i)$] $k_w\ge 4$.
		\item[$(ii)$] $k_w=3$ and $r_w\le 51$.
		\item[$(iii)$] $k_w=2$ and $r_w\le 5$.
	\end{enumerate}
	Then $\Tt_H(2,0)\Tt_H(0,2)\ge 1$, with equality if and only if every
	component of $H$ is a single edge.
\end{proposition}

By invariance under the replacement of parallel edges by single edges,
the corresponding statement also holds for bipartite multigraphs whose
underlying simple graphs satisfy the stated conditions. In this case,
equality holds if and only if each component consists of two vertices
joined by one or more edges.

Throughout the paper, all graphs and matroids are finite. Graphs are
undirected and simple unless otherwise stated, and multigraphs may
have loops and parallel edges. We refer to~\cite{Notes} for undefined
notions on matroids and graphs.

The remainder of the paper is organised as follows. In Section~2,
we establish the preliminary identities and local estimates, and prove
Proposition~\ref{prop:two}. In Section~\ref{sec:bound}, we prove the
multiplicative permutation Tutte inequality at $x=x_*$. Section~\ref{sec:sharp}
establishes the sharpness of this bound and proves Corollary~\ref{cor:graphic}.
We conclude in Section~5 with further remarks on the extremal construction
and related threshold problems.

\section{Preliminaries}

We first establish a probabilistic representation of the permutation
Tutte polynomial and derive local estimates that will be used in the
proofs of Theorem~\ref{thm:main} and Proposition~\ref{prop:two}.

Let $H=(A,B,E)$ be a bipartite multigraph. Assign to each vertex $w$
of $H$ an independent random variable $u_w$ uniformly distributed on
$[0,1]$. Almost surely the labels are distinct,
and their relative order is uniform. Thus $\Tt_H(x,0)$ is the expected
weight of the labelling in which each active vertex of $A$ has weight
$x$, each active vertex of $B$ has weight zero and every other vertex
has weight one. The weight of a labelling is the product of its vertex
weights. Interchanging $A$ and $B$ gives $\Tt_H(0,x)$.

By independence of the labels on distinct components, $\Tt_H(x,y)$
is multiplicative over components. Hence
interchanging the two parts on any component preserves
$\Tt_H(x,0)\Tt_H(0,x)$, so this product does not depend on the choice
of bipartition of $H$. By passing to
the underlying simple graph and considering its components, we need only
prove the bound in Theorem~\ref{thm:main} for connected simple bipartite
graphs without isolated vertices.

For the star $K_{1,k}$ with $k\ge 1$, place the centre in $A$. Its
position in the ordering is uniform on $\{1,\ldots,k+1\}$. Only the
largest position contributes to $\Tt_{K_{1,k}}(x,0)$. For
$\Tt_{K_{1,k}}(0,x)$, the other $k$ positions give $k,k-1,\ldots,1$
active leaves, respectively.
Hence, for $x\ge 2$,
\begin{align*}
	\Tt_{K_{1,k}}(x,0)\Tt_{K_{1,k}}(0,x)
	=\frac{x^2}{(k+1)^2}\sum_{i=0}^{k-1}x^i\ge\frac{4(2^k-1)}{(k+1)^2}\ge 1.
\end{align*}
Here $4(2^k-1)\ge 4\bigl(k+\binom{k}{2}\bigr)=2k(k+1)\ge(k+1)^2$.
Equality throughout holds precisely when $x=2$ and $k=1$.

Henceforth, let $H$ be a connected simple bipartite graph without
isolated vertices that is not a star. Delete all leaves of $H$
simultaneously to obtain $H_0$, and set $A_0=A\cap V(H_0)$ and
$B_0=B\cap V(H_0)$. The internal vertices of a shortest path between
two vertices of $H_0$ also belong to $H_0$. Thus $H_0$ is connected,
and it has at least two vertices since $H$ is not a star. In particular,
$r_w=d_{H_0}(w)\ge 1$ and $k_w+r_w\ge 2$ for every $w\in V(H_0)$.

To integrate out the leaf labels, write $\delta_w$ for the indicator of the event that $u_w>u_v$ for every
$v\in N_{H_0}(w)$. Define
\begin{equation}\label{eq:weights}
	W_w^A=
	\begin{cases}
		u_w^{k_w}\bigl(1+(x-1)\delta_w\bigr),& w\in A_0,\\[3pt]
		\bigl(x-(x-1)u_w\bigr)^{k_w}-\delta_wu_w^{k_w},& w\in B_0.
	\end{cases}
\end{equation}
Define $W_w^B$ by interchanging $A_0$ and $B_0$ in \eqref{eq:weights}.

\begin{lemma}\label{lem:leaf}
	For $x\ge 1$,
	\begin{align*}
		\Tt_H(x,0)&=\E\prod_{w\in V(H_0)}W_w^A,\\
		\Tt_H(0,x)&=\E\prod_{w\in V(H_0)}W_w^B.
	\end{align*}
	All the factors $W_w^A$ are nonnegative, nondecreasing in each label
	on $A_0$ and nonincreasing in each label on $B_0$. For $W_w^B$ the
	directions of monotonicity are reversed.
\end{lemma}

\begin{proof}
	Fix the labels on $H_0$. Each leaf has a unique neighbour in $H_0$.
	The sets of leaves adjacent to distinct vertices of $H_0$ are disjoint,
	so we can integrate over the leaf labels separately for each vertex
	of $H_0$.
	
	For $w\in A_0$, all its leaves must have labels less than $u_w$ to give
	a nonzero contribution to $\Tt_H(x,0)$. This has probability $u_w^{k_w}$,
	and then $w$ is active exactly when $\delta_w=1$. For $w\in B_0$, each leaf
	has mean weight $u_w+x(1-u_w)$. We must subtract the contribution for
	which $w$ is active. This occurs when $\delta_w=1$ and all its leaves have
	labels less than $u_w$, in which case each leaf has weight one. This
	gives \eqref{eq:weights}, also when $k_w=0$.
	
	For $w\in B_0$, we have $x-(x-1)u_w\ge u_w$, so $W_w^A\ge 0$. The first term of
	$W_w^A$ is nonincreasing in $u_w$, while the subtracted term is
	nondecreasing in $u_w$ and nonincreasing in each neighbouring label.
	For $w\in A_0$, nonnegativity and the claimed monotonicity are immediate
	from \eqref{eq:weights}.
	The assertions for $W_w^B$ follow by symmetry.
\end{proof}

The common coordinatewise monotonicity of the weights allows us to
apply a correlation inequality after restricting the integration domain.
For each $w\in V(H_0)$, choose $c_w$ with $0<c_w\le 1$. Let
$\E_A$ denote expectation when the labels are independent and uniform
on $[0,1]$ for $w\in A_0$ and on $[0,c_w]$ for $w\in B_0$. Define
$\E_B$ by interchanging the two parts. For $U\subseteq V(H_0)$, set
\[
J_A(U)=\left(\prod_{w\in U\cap B_0}c_w\right)
\E_A\prod_{w\in U}W_w^A,
\]
and define $J_B(U)$ analogously. Write $J_A(w)$ and $J_B(w)$ when
$U=\{w\}$.

\begin{lemma}\label{lem:partition}
	Let $\mathcal P$ be a partition of $V(H_0)$. For $x\ge 1$,
	\begin{align}
		\Tt_H(x,0)&\ge \prod_{U\in\mathcal P}J_A(U),\label{eq:partA}\\
		\Tt_H(0,x)&\ge \prod_{U\in\mathcal P}J_B(U).\label{eq:partB}
	\end{align}
\end{lemma}

\begin{proof}
	We recall the correlation inequality used in~\cite{Bperm,Cs}.
	Let $f$ and $g$ be bounded measurable functions of independent random
	variables, monotone in the same direction in each variable.
	For one variable $X$ and an independent copy $X'$ we have
	\[
	2\bigl(\E[f(X)g(X)]-\E[f(X)]\E[g(X)]\bigr)
	=\E[(f(X)-f(X'))(g(X)-g(X'))]\ge 0.
	\]
	Apply this inequality to the last variable with the others fixed.
	The two conditional means retain the required monotonicity in the
	remaining variables, so induction proves the inequality for any finite
	number of variables. For nonnegative functions, products retain the
	same monotonicity. The result for any finite family of such functions
	now follows by induction on its size.
	
	In Lemma~\ref{lem:leaf}, restrict $u_w$ to $[0,c_w]$ for each $w\in B_0$.
	The integrand is nonnegative. Applying the preceding inequality to the
	products over the parts of $\mathcal P$ gives
	\[
	\Tt_H(x,0)\ge
	\left(\prod_{w\in B_0}c_w\right)
	\prod_{U\in\mathcal P}\E_A\prod_{w\in U}W_w^A
	=\prod_{U\in\mathcal P}J_A(U).
	\]
	This proves \eqref{eq:partA}. Interchanging the two parts gives
	\eqref{eq:partB}.
\end{proof}

We next evaluate the singleton factors in Lemma~\ref{lem:partition}.
For an integer $k\ge 0$, $x\ge 1$ and $0\le t\le 1$, set
\begin{align}
	P_k(x,t)&=\int_0^1 u^k\,du+(x-1)\int_t^1u^k\,du
	=\frac{x-(x-1)t^{k+1}}{k+1},\label{eq:P}\\
	Q_k(x,t)&=\int_0^t\bigl(x-(x-1)u\bigr)^k\,du.\label{eq:Q}
\end{align}
For $w\in A_0$, write $k=k_w$ and $r=r_w$. Conditioning on $u_w=u$
under $\E_A$ gives
\begin{equation}\label{eq:unrestricted}
	J_A(w)=\int_0^1 u^k\left(1+(x-1)
	\prod_{v\in N_{H_0}(w)}\min\{1,u/c_v\}\right)\,du.
\end{equation}
Under $\E_B$ the neighbours of $w$ in $H_0$ have independent uniform
labels on $[0,1]$. Given $u_w=u$, the probability that they all have
labels less than $u$ is $u^r$. Including the factor $c_w$ gives
\begin{equation}\label{eq:restricted}
	J_B(w)=Q_k(x,c_w)-\frac{c_w^{k+r+1}}{k+r+1}.
\end{equation}
For $w\in B_0$, the roles of $J_A(w)$ and $J_B(w)$ are interchanged.
If $c_v=t>0$ for all neighbours of $w$ in $H_0$, the integral in
\eqref{eq:unrestricted} splits at $t$ and evaluates to
\begin{equation}\label{eq:common}
	P_k(x,t)+\frac{(x-1)t^{k+1}}{k+r+1}.
\end{equation}

In particular, when all cutoffs equal $t>0$, the product of the
singleton factors converges to $P_k(x,t)Q_k(x,t)$ as $r\to\infty$
with $x,k,t$ fixed. This observation connects the local estimates
with the asymptotic analysis in Section~\ref{sec:sharp}.

\begin{proof}[Proof of Proposition~\ref{prop:two}]
	By multiplicativity and the star calculation above, it suffices
	to consider a connected graph which is not a star. Take
	$x=2$ and $c_w=1$ for each $w$ in Lemma~\ref{lem:partition}, and use
	the partition into singletons. By \eqref{eq:restricted} and
	\eqref{eq:common}, the factor $J_A(w)J_B(w)$ for a vertex $w$ with $k$
	leaves and $r$ other neighbours is
	\[
	\left(\frac{2^{k+1}-1}{k+1}-t\right)
	\left(\frac{1}{k+1}+t\right),
	\]
	where $t=1/(k+r+1)$. For $k\ge 2$, this product is strictly increasing
	in $t$ on $[0,1/(k+2)]$, since its derivative is
	$(2^{k+1}-2)/(k+1)-2t>0$. For $k=2$ and $r=5$ its value is
	$583/576$, and for $k=3$ and $r=51$ it is $48439/48400$. For $k\ge 4$
	its value at $t=0$ is
	\[
	\frac{2^{k+1}-1}{(k+1)^2}\ge\frac{31}{25},
	\]
	since the ratio of consecutive terms exceeds $2(5/6)^2>1$.
	Thus every factor exceeds $1$. The equality statement follows
	by considering the star components.
\end{proof}

\section{Proof of the inequality at the threshold}\label{sec:bound}

Let $b$ be the unique real root of
\begin{equation}\label{eq:b}
	b^3+b^2+b=2.
\end{equation}
Indeed, the derivative $3b^2+2b+1=2b^2+(b+1)^2$ is positive on $\mathbb R$,
so the left-hand side is strictly increasing and $b>0$. Since $x=1$ is not
a root of the cubic in Theorem~\ref{thm:main}, substituting $b=1/(x-1)$
shows that $x_*=1+1/b$ is its unique real root. Direct substitution
in \eqref{eq:b} gives
\begin{equation}\label{eq:bracket}
	0.810<b<0.811.
\end{equation}
For the rest of this section, let $x=x_*$. The choice of $b$ gives
\begin{equation}\label{eq:contact}
	P_k(x,b)Q_k(x,b)=1\qquad (k=0,1).
\end{equation}
Indeed, $P_0(x,b)=1/b$ and $Q_0(x,b)=b$. For $k=1$ we have
\[
P_1(x,b)Q_1(x,b)
=\frac{x-b}{2}\left(1+\frac b2\right)
=\frac{3+2/b-b-b^2}{4}=1,
\]
where the last equality follows from $2/b=1+b+b^2$.

Let $H$ be a connected simple bipartite graph without isolated vertices
which is not a star. If we take $c_w=b$ for every $w$ and partition $V(H_0)$ into singletons,
a vertex with $k_w=0$ and $r_w=2$ contributes
\[
\left(\frac1b+\frac13\right)\left(b-\frac{b^3}{3}\right)
=1+\frac b9(3-3b-b^2)<1.
\]
We shall pair some of these vertices and increase $c_w$ for the others.

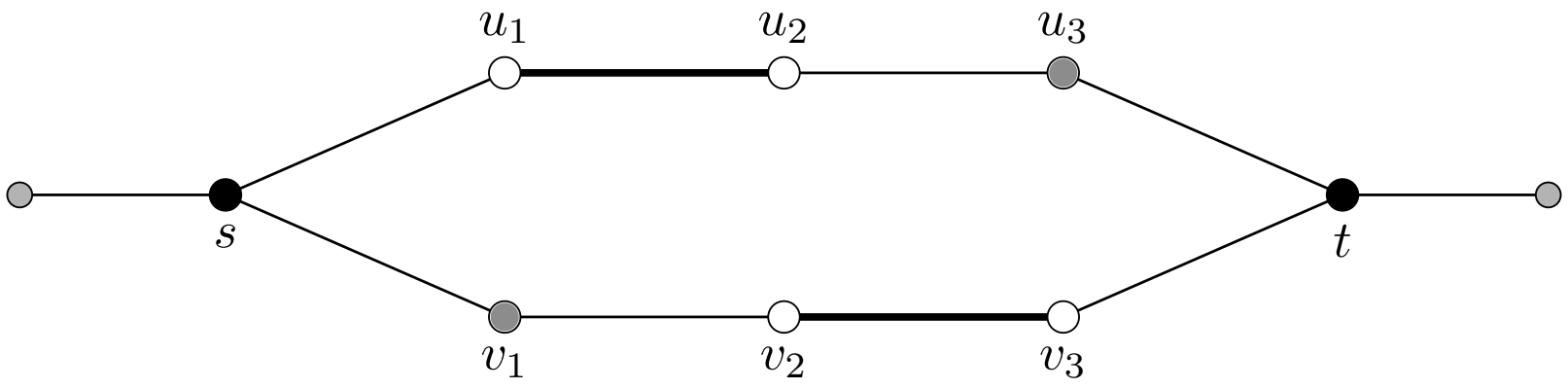
\begin{figure}[H]
	\centering
	\begin{tikzpicture}[line width=.52pt]
		\node[vertex,label=below:$s$] (s) at (0,0) {};
		\node[vertex,label=below:$t$] (t) at (7.6,0) {};
		\node[leaf] (s0) at (-1.4,0) {};
		\node[leaf] (t0) at (9,0) {};
		\foreach \i in {1,2,3}{
			\node[vertex,fill=white,label=above:$u_{\i}$] (u\i) at (1.9*\i,.83) {};
			\node[vertex,fill=white,label=below:$v_{\i}$] (v\i) at (1.9*\i,-.83) {};
		}
		\draw (s0)--(s) (t)--(t0);
		\draw (s)--(u1) (u2)--(u3)--(t);
		\draw (s)--(v1)--(v2) (v3)--(t);
		\draw[line width=1.45pt] (u1)--(u2) (v2)--(v3);
		\fill[black!45] (u3.center) circle (.96mm) (v1.center) circle (.96mm);
	\end{tikzpicture}
	\caption{The two thick edges form a maximal matching of the induced subgraph $H_0[V_2]$.
		Here $I=\{u_3,v_1\}$ (grey), $V(H_0)\setminus V_2=\{s,t\}$ (black),
		and the two unlabelled small grey vertices are leaves.}
	\label{fig:matching}
\end{figure}

Let $V_2=\{w\in V(H_0): k_w=0,\ r_w=2\}$.
Recall that $r_w\ge 1$ and $k_w+r_w\ge 2$ for every
$w\in V(H_0)$. Thus each vertex in $V(H_0)\setminus V_2$
satisfies exactly one of the following three conditions: $k_w=0,\ r_w\ge 3$; $k_w=1,\ r_w\ge 1$; $k_w\ge 2,\ r_w\ge 1$.
Choose a maximal matching $\mathcal M$ in the induced subgraph $H_0[V_2]$, and let $I$ be the
set of vertices in $V_2$ not covered by $\mathcal M$. By maximality,
$I$ is independent. Form a partition $\mathcal P$ by taking the endvertices of
each matching edge as one pair and all remaining vertices of $H_0$ as
singletons. See Figure~\ref{fig:matching}.

Set $d=7/8$ and $\lambda=101/100$. In Lemma~\ref{lem:partition} we take
\[
c_w=
\begin{cases}
	d,& w\in I,\\
	b,& w\in V(H_0)\setminus I.
\end{cases}
\]
The next two lemmas give the estimates for the parts of $\mathcal P$.

\begin{lemma}\label{lem:pairs}
	If $w\in I$, then $J_A(w)J_B(w)>\lambda^2$.
	If $U$ is the pair of endvertices of an edge of $\mathcal M$, then
	$J_A(U)J_B(U)>1$.
\end{lemma}

\begin{proof}
	Both neighbours of a vertex $w\in I$ lie outside $I$. By
	\eqref{eq:restricted}, \eqref{eq:common} and \eqref{eq:bracket},
	\[
	J_A(w)J_B(w)
	=\left(\frac1b+\frac13\right)\left(d-\frac{d^3}{3}\right)
	>\left(\frac{1000}{811}+\frac13\right)\left(\frac78-\frac13\left(\frac78\right)^3\right)
	>\lambda^2.
	\]
	
	Let $U=\{w_1,w_2\}$ be the pair of endvertices of an edge
	of $\mathcal M$, with $w_1\in A_0$ and $w_2\in B_0$.
	Write $u=u_{w_1}$ and $v=u_{w_2}$, and let $z_1$ and $z_2$
	be the other neighbours of $w_1$ and $w_2$, respectively.
	Since $H_0$ is a simple bipartite graph, the four vertices
	$w_1,w_2,z_1,z_2$ are distinct.
	Under $\E_A$, the labels of $z_1$ and $z_2$ are independent
	and uniform on $[0,c]$ and $[0,1]$, respectively, where
	$c=c_{z_1}\le 1$. Since $k_{w_1}=k_{w_2}=0$, conditioning
	on $u$ and $v$ gives that for $u\ne v$,
	\[
	\E_A[W_{w_1}^AW_{w_2}^A\mid u,v]
	=
	\begin{cases}
		1-v,&u<v,\\[3pt]
		1+b^{-1}\min\{1,u/c\},&u>v.
	\end{cases}
	\]
	Indeed, if $u<v$, then $\delta_{w_1}=0$, whereas
	$\delta_{w_2}=1$ precisely when $u_{z_2}<v$.
	If $u>v$, then $\delta_{w_2}=0$, whereas
	$\delta_{w_1}=1$ precisely when $u_{z_1}<u$.
	Since $c\le 1$, we have $1+b^{-1}\min\{1,u/c\}\ge 1+u/b$.
	
	The factor $b$ in $J_A(U)$ cancels the density $1/b$ of $v$. Hence
	\begin{align*}
		J_A(U)
		\ge \int_0^b\left[v(1-v)+\int_v^1\left(1+\frac ub\right)\,du\right]\,dv=\frac12+b-\frac{b^2}{6}-\frac{b^3}{3}=\frac{b^2+8b-1}{6}>1,
	\end{align*}
	where we used \eqref{eq:b} and $b>0.810$. Interchanging the two parts, we have $J_B(U)>1$.
\end{proof}

\begin{lemma}\label{lem:single}
	Let $w\in V(H_0)\setminus V_2$ and $j=|N_{H_0}(w)\cap I|$. Then
	\[
	\lambda^jJ_A(w)J_B(w)>1.
	\]
\end{lemma}

\begin{proof}
	By symmetry we may assume that $w\in A_0$. Write $k=k_w$ and $r=r_w$.
	Of the $r$ neighbours of $w$ in $H_0$,
	exactly $j$ have $c_v=d$ and the others have $c_v=b$. Splitting
	\eqref{eq:unrestricted} at $b$ and using \eqref{eq:restricted} and
	$x-1=1/b$, we obtain
	\begin{equation}\label{eq:split}
		J_A(w)J_B(w)=
		\left(R_j+\frac{b^k(b/d)^j}{k+r+1}\right)
		\left(Q_k(x,b)-\frac{b^{k+r+1}}{k+r+1}\right),
	\end{equation}
	where
	\[
	R_i=\frac{1}{k+1}+\frac1b\int_b^1 u^k\min\{1,u/d\}^{i}\,du,
	\]
	and $i\ge 0$.
	Indeed, the contribution from the second term of \eqref{eq:unrestricted} over
	$[0,b]$ is
	\[
	\frac1b\int_0^b u^k(u/b)^{r-j}(u/d)^j\,du
	=\frac{b^k(b/d)^j}{k+r+1}.
	\]
	
	Suppose first that $k=0$ or $1$. We have $R_0=P_k(x,b)$. For $i\ge 0$,
	\begin{align*}
		R_i-R_{i+1}
		=\frac1b\int_b^d u^k(u/d)^i(1-u/d)\,du\le\frac{(d-b)^2}{2bd}
		<\frac1{300}<\frac{\lambda-1}{2},
	\end{align*}
	where the second inequality follows from $b>0.81$. Since
	$R_{i+1}\ge 1/(k+1)\ge 1/2$, it follows that
	$R_i<\lambda R_{i+1}$. Hence $\lambda^jR_j\ge P_k(x,b)$, including
	the case $j=0$.
	
	Set $z=b^k(b/d)^r/(k+r+1)$. Since $j\le r$ and $b<d$, we have
	$b^k(b/d)^j/(k+r+1)\ge z$. Moreover, $b^{k+r+1}/(k+r+1)=bd^rz$.
	The second factor in \eqref{eq:split} is positive since
	$Q_k(x,b)\ge b>b^{k+r+1}/(k+r+1)$. Thus \eqref{eq:split} and \eqref{eq:contact} give
	\begin{align*}
		\lambda^jJ_A(w)J_B(w)
		\ge \bigl(P_k(x,b)+z\bigr)\bigl(Q_k(x,b)-bd^rz\bigr)=1+z\bigl[Q_k(x,b)-bd^r\bigl(P_k(x,b)+z\bigr)\bigr].
	\end{align*}
	Since $z>0$ and $Q_k(x,b)\ge b$, it suffices to show that
	$d^r(P_k(x,b)+z)<1$. If $k=0$, then $r\ge 3$ as $w\notin V_2$, and
	\[
	d^r\bigl(P_0(x,b)+z\bigr)
	\le d^3\left(\frac1b+\frac14\right)
	<\left(\frac78\right)^3\left(\frac{100}{81}+\frac14\right)<1.
	\]
	If $k=1$, then $r\ge 1$ and $P_1(x,b)=(x-b)/2<3/4$ by
	\eqref{eq:bracket}. Thus
	\[
	d^r\bigl(P_1(x,b)+z\bigr)
	<\frac78\left(\frac34+\frac13\right)<1.
	\]
	
	It remains to consider $k\ge 2$. Keeping only the interval $[d,1]$ in
	the integral defining $R_j$, we obtain
	\[
	R_j\ge\frac{1+(1-d^{k+1})/b}{k+1}>\frac{7}{5(k+1)},
	\]
	since $1+(1-d^3)/0.811>7/5$. Since $r\ge 1$, we have
	$b^{k+r+1}/(k+r+1)\le b^{k+2}/(k+1)$. Using $x-(x-1)b=x-1$
	in \eqref{eq:Q}, we have
	\[
	Q_k(x,b)-\frac{b^{k+r+1}}{k+r+1}
	\ge\frac{b\bigl(x^{k+1}-(x-1)^{k+1}-b^{k+1}\bigr)}{k+1}.
	\]
	Denote the numerator on the right by $a_k$. By \eqref{eq:bracket},
	\[
	a_2=b+3+\frac3b-b^4>7.
	\]
	Also,
	\[
	a_{k+1}-xa_k=b\bigl((x-1)^{k+1}+(x-b)b^{k+1}\bigr)>0.
	\]
	Thus $a_k/(k+1)^2$ increases with $k\ge 2$, since the ratio
	of successive terms exceeds $9x/16>1$. By \eqref{eq:split},
	\[
	\lambda^jJ_A(w)J_B(w)
	>\frac{7a_k}{5(k+1)^2}\ge\frac{7a_2}{45}>\frac{49}{45}>1.
	\qedhere
	\]
\end{proof}

\begin{proof}[Proof of sufficiency in Theorem~\ref{thm:main}]
	For $w\in V(H_0)\setminus V_2$, set $j_w=|N_{H_0}(w)\cap I|$.
	Counting the edges from $I$ to $V(H_0)\setminus V_2$ gives
	\[
	\sum_{w\in V(H_0)\setminus V_2}j_w\le 2|I|.
	\]
	By Lemmas~\ref{lem:partition}, \ref{lem:pairs} and \ref{lem:single},
	\begin{align*}
		\Tt_H(x,0)\Tt_H(0,x)
		&\ge\prod_{U\in\mathcal P}J_A(U)J_B(U)\\
		&>\lambda^{2|I|-\sum_{w\in V(H_0)\setminus V_2}j_w}\ge 1.
	\end{align*}
	The partition is nonempty and each local bound is strict, even when
	$H$ is an even cycle and $V_2=V(H_0)$. The star bound and multiplicativity
	give strict inequality for every nonempty bipartite graph without
	isolated vertices, and hence for every such multigraph. This persists
	for $x\ge x_*$ by nonnegativity of the coefficients. The graph with no
	vertices gives equality.
\end{proof}

\section{Sharpness of the bound}\label{sec:sharp}

For integers $N\ge 2$ and $0\le s\le N$, let $H_{N,s}$ be the simple
graph obtained from $K_{N,N}$ by attaching one leaf to each of $N-s$
vertices in each part. It has $4N-2s$ vertices and an automorphism
interchanging its two parts. Hence
\begin{equation}\label{eq:symmetry}
	\Tt_{H_{N,s}}(x,0)=\Tt_{H_{N,s}}(0,x).
\end{equation}
Csikv\'ari~\cite[Conjecture~7.4]{Cs} conjectured that $H_{N,0}$ minimises
the product in \eqref{eq:target} at $x=2$ among bipartite graphs of
order $4N$ without isolated vertices. Z.~He~\cite{He} gave a counterexample
by comparing $H_{6401m,0}$ and $H_{6402m,2m}$, both of order $25604m$.
Here we vary $s/N$ to determine the threshold in \eqref{eq:target}.

For the doubled uniform matroid, Csikv\'ari~\cite[Section~3]{Cs} used
the largest labels in both parts of the complete bipartite graph.
We need only the largest label in one part. For $x\ge 1$, $0\le t\le 1$
and $k=0,1$, put $g_k(x,t)=P_k(x,t)Q_k(x,t)$. By \eqref{eq:P} and \eqref{eq:Q},
\begin{align}
	g_0(x,t)&=t\bigl(x-(x-1)t\bigr),\label{eq:g0}\\
	g_1(x,t)&=\frac{x-(x-1)t^2}{2}
	\left(xt-\frac{x-1}{2}t^2\right).\label{eq:g1}
\end{align}
For $0\le p\le 1$, set
\begin{align*}
	F_p(x,t)&=g_0(x,t)^p g_1(x,t)^{1-p},\\
	L_p(x)&=\max\{F_p(x,t):0\le t\le 1\}.
\end{align*}

\begin{lemma}\label{lem:rate}
	For $x\ge 1$, $N\ge 2$ and $0\le s\le N$, we have
	\[
	\left(\frac{N}{N+1}\right)^N L_{s/N}(x)^N
	\le \Tt_{H_{N,s}}(x,0)
	\le Nx^2 L_{s/N}(x)^{N-1}.
	\]
	Consequently, if $s/N\to p\in[0,1]$ as $N\to\infty$, then
	\[
	\lim_{N\to\infty}\Tt_{H_{N,s}}(x,0)^{1/N}=L_p(x).
	\]
\end{lemma}

\begin{proof}
	Fix $x\ge1$. Since $s$ vertices in each part of $H_0=K_{N,N}$ have no leaf, we have
	\[
	\prod_{w\in B_0}g_{k_w}(x,t)=F_{s/N}(x,t)^N.
	\]
	For $0<t\le 1$, take all $c_w=t$ and apply \eqref{eq:partA} to
	singletons. By \eqref{eq:common} each $w\in A_0$ contributes at least
	$P_{k_w}(x,t)$. For $w\in B_0$, set $k=k_w$. Since $r_w=N$ and
	$t^{k+N+1}\le t\le Q_k(x,t)$, \eqref{eq:restricted} gives
	\[
	J_A(w)=Q_k(x,t)-\frac{t^{k+N+1}}{k+N+1}
	\ge\frac{N}{N+1}Q_k(x,t).
	\]
	Multiply these estimates and maximise over $t$. The maximum occurs
	at a positive $t$ since $F_{s/N}(x,0)=0<F_{s/N}(x,1)$.
	
	Next omit the subtracted terms in \eqref{eq:weights} for $B_0$ and
	set $t=\max\{u_v:v\in B_0\}$. With these labels fixed, each $v\in A_0$
	contributes $P_{k_v}(x,t)$ since it is adjacent to all of $B_0$.
	Almost surely a unique $w\in B_0$ has label $t$. Integrating the
	remaining labels on $[0,t]$ gives $Q_{k_v}(x,t)$ for each $v\in B_0\setminus\{w\}$.
	The weight at $w$ is $\partial_t Q_{k_w}(x,t)$. Pairing vertices with
	equal numbers of leaves across the two parts gives
	\[
	\Tt_{H_{N,s}}(x,0)\le
	\sum_{w\in B_0}\int_0^1
	P_{k_w}(x,t)\,\partial_t Q_{k_w}(x,t)
	\prod_{v\in B_0\setminus\{w\}}g_{k_v}(x,t)\,dt.
	\]
	The integrand in \eqref{eq:Q} is nonincreasing. Thus
	$t\,\partial_t Q_k(x,t)\le Q_k(x,t)$. It follows that $t$ times
	each integrand in the last display is at most
	\[
	F_{s/N}(x,t)^N\le x^2t\,L_{s/N}(x)^{N-1},
	\]
	since $g_k(x,t)\le x^2t$ for $k=0,1$. Cancelling $t$ for $t>0$ and
	integrating proves the upper bound.
	
	The bound $F_p(x,t)\le x^2t$ gives continuity at $t=0$ uniformly in
	$p$. Thus $F_p(x,t)$ is continuous on the unit square in $(p,t)$,
	and $L_p(x)$ is continuous in $p$. Taking $N$th roots proves the limit.
\end{proof}

\begin{proof}[Proof of necessity in Theorem~\ref{thm:main}]
	By \eqref{eq:contact}, both $g_0(x_*,b)$ and $g_1(x_*,b)$ are equal to
	one. Differentiating \eqref{eq:g0} and \eqref{eq:g1} with respect to $t$
	and using \eqref{eq:b}, we obtain
\[\partial_t g_0(x_*,b)=x_*-2>0,\]
\[\partial_t g_1(x_*,b)=-\left(1+\frac b2\right)+\frac{x_*-b}{2b}=-\frac{2b^2-2b+1}{2b^2}<0.\]

	It follows that there is a unique $p_*\in(0,1)$ for which
	$\partial_t\log F_{p_*}(x_*,b)=0$. In fact,
	\[
	p_*=\frac{-\partial_t g_1(x_*,b)}
	{\partial_t g_0(x_*,b)-\partial_t g_1(x_*,b)}
	=2b^2-2b+1.
	\]
	
	For $0<t\le 1$, the factors in \eqref{eq:g0} and \eqref{eq:g1} are
	positive and concave in $t$. Their logarithms are concave, and $\log t$
	is strictly concave. Hence $\log F_{p_*}(x_*,t)$ is strictly concave.
	Since $F_{p_*}(x_*,0)=0$, we obtain
	\[
	L_{p_*}(x_*)=F_{p_*}(x_*,b)=1.
	\]
	Now let $1\le x<x_*$. For $0<t\le 1$, both $g_0(x,t)$ and $P_1(x,t)$
	are nondecreasing in $x$, while $Q_1(x,t)$ is strictly increasing
	since $t-t^2/2>0$. As $p_*<1$, we have $F_{p_*}(x,t)<F_{p_*}(x_*,t)$
	for all such $t$. Thus $L_{p_*}(x)<1$ by continuity on $[0,1]$.
	Taking $s=\lfloor p_*N\rfloor$ in Lemma~\ref{lem:rate} and using
	\eqref{eq:symmetry}, we obtain
	\[
	\Tt_{H_{N,s}}(x,0)\Tt_{H_{N,s}}(0,x)<1
	\]
	for all sufficiently large $N$. The examples for $x=1$ also work for
	$0\le x<1$ by nonnegativity of the coefficients. Together with
	Section~\ref{sec:bound}, this proves the theorem.
\end{proof}

\begin{figure}[htbp]
	\centering
	\begin{tikzpicture}[font=\small,line width=.55pt,
		extra/.style={dash pattern=on 2.4pt off 1.6pt,black!75},
		edgelabel/.style={inner sep=1.8pt,font=\small}]
		\begin{scope}[yshift=5pt]
			\foreach \i in {1,2,3,4}{
				\node[vertex] (e\i) at (0,2.85-.95*\i) {};
				\node[vertex] (f\i) at (2.65,2.85-.95*\i) {};
			}
			\foreach \i in {1,2,3,4}{
				\foreach \j in {1,2,3,4}
				\draw[black!65,line width=.42pt] (e\i)--(f\j);
				\node[above left=1pt,edgelabel] at (e\i) {$e_{\i}$};
				\node[above right=1pt,edgelabel] at (f\i) {$f_{\i}$};
			}
			\foreach \i in {1,2}{
				\node[leaf,label=left:$e'_{\i}$] (g\i) at (-1.02,2.85-.95*\i) {};
				\node[leaf,label=right:$f'_{\i}$] (h\i) at (3.67,2.85-.95*\i) {};
				\draw (g\i)--(e\i) (f\i)--(h\i);
			}
			\node at (1.325,-2.38) {$(a)\quad H_{4,2}$};
		\end{scope}
		\begin{scope}[shift={(5.68,.38)}]
			\foreach \i in {0,1,2,3,4}
			\node[vertex] (p\i) at (1.48*\i,0) {};
			\node[left=1pt] at (p0) {$a$};
			\node[right=1pt] at (p4) {$z$};
			\foreach \i/\j in {1/0,2/1,3/2,4/3}
			\draw (p\j)--node[edgelabel,below] {$e_{\i}$} (p\i);
			\foreach \i/\j in {1/0,2/1}
			\draw[extra] (p\j) to[bend left=30]
			node[above=1pt,edgelabel] {$e'_{\i}$} (p\i);
			\node[vertex,label=above:$y_1$] (y1) at (2.96,2.28) {};
			\node[vertex,label=above:$y_2$] (y2) at (2.96,1.21) {};
			\draw (p0) .. controls (.25,1.73) and (1.32,2.28) ..
			node[pos=.55,above left,edgelabel] {$f'_1$} (y1);
			\draw (p0) .. controls (.54,1.03) and (1.55,1.21) ..
			node[pos=.61,above,edgelabel] {$f'_2$} (y2);
			\draw[extra] (y1) .. controls (4.60,2.28) and (5.67,1.73) ..
			node[pos=.45,above right,edgelabel] {$f_1$} (p4);
			\draw[extra] (y2) .. controls (4.37,1.21) and (5.38,1.03) ..
			node[pos=.39,above,edgelabel] {$f_2$} (p4);
			\draw[extra] (p0) .. controls (.94,-1.20) and (4.98,-1.20) ..
			node[below,edgelabel] {$f_3$} (p4);
			\draw[extra] (p0) .. controls (.54,-2.16) and (5.38,-2.16) ..
			node[below,edgelabel] {$f_4$} (p4);
			\node at (2.96,-2.58) {$(b)\quad G$};
		\end{scope}
	\end{tikzpicture}
	\caption{The simple graph $H_{4,2}$ in $(a)$ is the local basis exchange graph of the
		spanning tree formed by the solid edges of the planar multigraph in $(b)$.}
	\label{fig:example}
\end{figure}
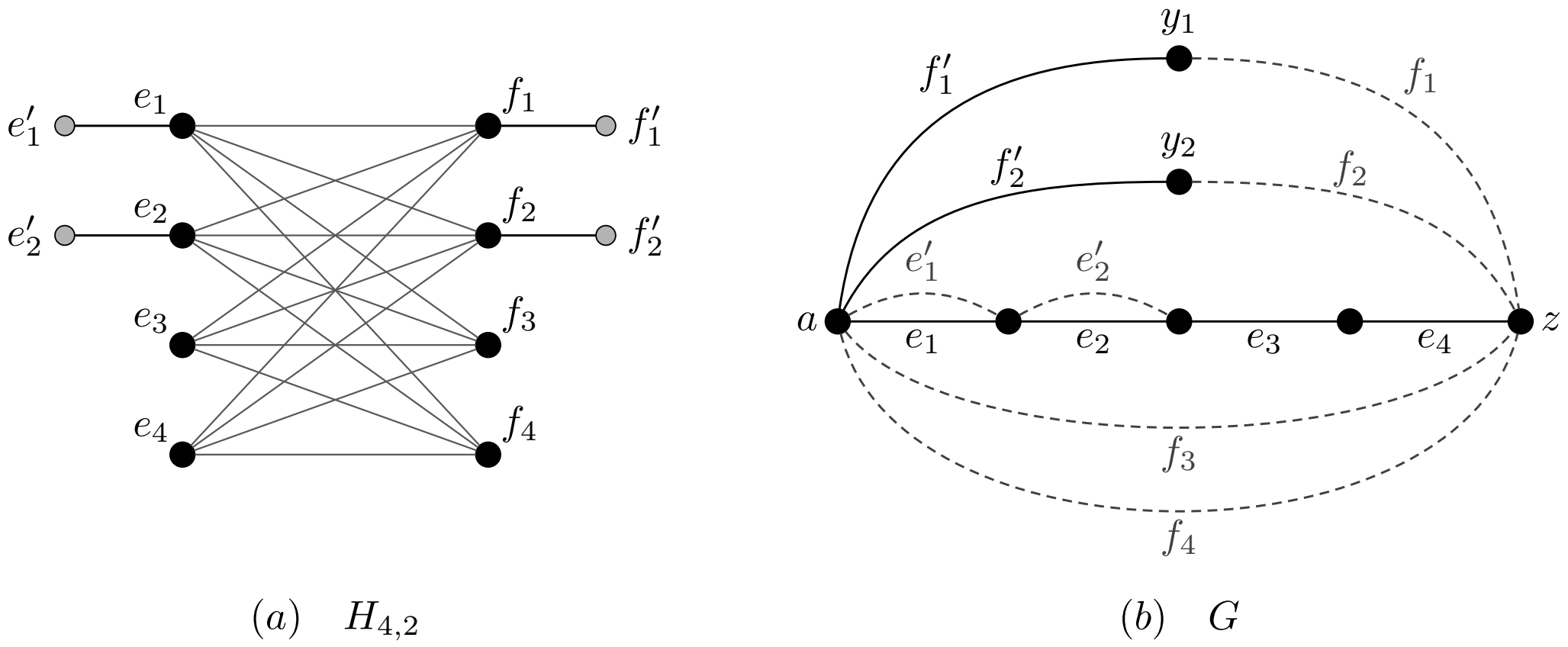

\begin{proof}[Proof of Corollary~\ref{cor:graphic}]
	If $G$ has neither loops nor bridges, then $H[T]$ has no isolated
	vertices. Thus it suffices to realise each $H_{N,s}$ as such a graph.
	
	Start with a path from $a$ to $z$ with edges $e_1,\ldots,e_N$ in this
	order. For $1\le i\le N-s$, add an edge $e'_i$ parallel to $e_i$ and a
	path $a y_i z$ of length two, where the $y_i$ are distinct new vertices.
	Denote $a y_i$ by $f'_i$ and $y_i z$ by $f_i$. For $N-s<i\le N$, add
	an edge $f_i$ joining $a$ and $z$. The resulting multigraph is planar,
	since the paths joining $a$ and $z$ can be drawn in parallel and each
	$e'_i$ can be drawn next to $e_i$. Every edge lies on a cycle.
	
	Let $T$ consist of the original path and all the edges $f'_i$. It is a
	spanning tree, since each $f'_i$ attaches one new vertex to the path.
	The path in $T$ joining the endvertices of $f_i$ consists of $e_1,\ldots,e_N$
	and, when $i\le N-s$, the edge $f'_i$. The fundamental cycle of $e'_i$
	is the $2$-cycle formed by the parallel edges $e_i$ and $e'_i$. Thus the $e_i$ and $f_i$ induce a
	$K_{N,N}$ in $H[T]$, with $e'_i$ adjacent only to $e_i$ and $f'_i$
	adjacent only to $f_i$ for $1\le i\le N-s$. Hence $H[T]\cong H_{N,s}$,
	as illustrated in Figure~\ref{fig:example}.
\end{proof}

\section{Concluding remarks}

The two cubics $x^3-9(x-1)$ and $2x^3-7x^2+7x-3$ are strictly
increasing for $x>2$. Direct substitution gives
\begin{align*}
	2.22668&<x_0<2.22669,\\
	2.2337519285&<x_*<2.2337519286.
\end{align*}
Thus $x_0<x_*$. By Corollary~\ref{cor:graphic}, even for planar multigraphs
one cannot obtain the sharp matroid constant $x_0$ by requiring
\eqref{eq:target} for each spanning tree. The ordinary Tutte polynomial
involves the sum over all spanning trees.

If $T$ is a spanning tree of a connected simple graph $G$, each non-tree
edge joins vertices at distance at least two in $T$. Hence $H[T]$ has no leaf in $E(G)\setminus E(T)$. For $s<N$,
the connected graph $H_{N,s}$ has leaves in both parts of its unique
bipartition and so cannot arise from a simple $G$. The corresponding
threshold when $G$ is required to be simple remains open.

Proposition~\ref{prop:two} concerns the distribution of leaves at $x=2$.
No lower bound on the minimum degree alone suffices. For every integer $k\ge 2$, Chen~\cite{Chen}
constructed a sequence of simple bipartite graphs with minimum degree and vertex
connectivity both equal to $k$ along which both factors tend to zero.

Liu~\cite{DLiu} studied complete bipartite graphs with a constant
number of leaves attached to each vertex within a part. In $H_{N,s}$
this number may vary within each part. Among all proportions $p\in[0,1]$,
only $p_*=2b^2-2b+1\approx 0.692865$ satisfies $L_p(x_*)=1$.
Indeed, $F_p(x_*,b)=1$ for every $p$. If $p\ne p_*$, the derivative
with respect to $t$ at $b$ is nonzero, so $L_p(x_*)>1$.

Even the simple rational proportion $p=2/3$, corresponding to the
explicit family $H_{3m,2m}$, yields a threshold strictly greater than
$x_0$.
Set $K(x,t)=g_0(x,t)^2g_1(x,t)$ and $t_0=0.80481761$. Substitution in
\eqref{eq:g0} and \eqref{eq:g1} gives the following rational bounds:
\begin{align*}
	K(2.2335615,t_0)<1-19\cdot10^{-9},\\
	|\partial_t\log K(2.2335615,t_0)|<6\cdot10^{-9},\\
	K(2.2335620,t_0)>1+4\cdot10^{-7}.
\end{align*}
As $K=F_{2/3}^3$, the concavity argument in Section~\ref{sec:sharp}
applies to $\log K(2.2335615,t)$ on $(0,1]$. Its tangent at $t_0$ is at
most $-13\cdot 10^{-9}$ there, by $\log u\le u-1$ and $|t-t_0|\le 1$.
Since $K(2.2335615,0)=0$, this proves $L_{2/3}(2.2335615)<1$. The third bound
gives $L_{2/3}(2.2335620)>1$. For $0<t\le 1$, $K(x,t)$ is
strictly increasing in $x\ge 1$. Since every maximiser has $t>0$, the
continuous function $L_{2/3}$ is strictly increasing. Its value is one
at a unique point $\xi$, where
\[
2.2335615<\xi<2.2335620.
\]

\section*{Acknowledgements}
Jun Ge is supported by the National Natural Science Foundation of China (No. 12371355) and by Sichuan Science and Technology Program (No. 2026NSFSC2032). 
Tianlong Ma is supported by the Natural Science Foundation of Xiamen Municipality (No. 3502Z202673038).

\section*{Declarations}
\noindent
{ \bf Conflict of interest}

The authors declare that they have no conflict of interest.

\noindent
{ \bf Declaration on the use of AI}

During the preparation of this work, the authors
used Gemini 4 neon to assist in exploring potential approaches to prove Theorem \ref{thm:main}, to draw figures and 
to polish the paper.
All AI-generated suggestions were verified and refined by the authors, who take full
responsibility for the correctness and originality of the paper.

\end{document}